\documentclass[final,1p,10pt,times]{elsarticle}
\usepackage[T1]{fontenc}

\usepackage{amsmath,amssymb,amsfonts,amsthm}
\usepackage{microtype}
\usepackage[hidelinks]{hyperref}
\usepackage{tikz}
\allowdisplaybreaks[1]
\theoremstyle{plain}
\newtheorem{theorem}{Theorem}[section]
\newtheorem{lemma}{Lemma}
\theoremstyle{definition}
\newtheorem{defn}{Definition}[section]
\theoremstyle{remark}
\newtheorem{remark}{Remark}
\numberwithin{equation}{section}
\makeatletter
\renewcommand\normalsize{\@setfontsize\normalsize{9.73pt}{10.4pt}%
	\abovedisplayskip 8pt plus2pt minus4pt
	\abovedisplayshortskip 0pt plus2pt
	\belowdisplayshortskip 5pt plus2pt minus3pt
	\belowdisplayskip\abovedisplayskip\let\@listi\@listI}
\def\ps@pprintTitle{\let\@oddhead\@empty\let\@evenhead\@empty\let\@oddfoot\@empty\let\@evenfoot\@empty}
\normalsize\makeatother
\DeclareMathSizes{9.73}{9.4}{6.58}{4.7}
\begin{document}
	\begin{frontmatter}
		\title{Counting $(s,ms\pm 2)$-core and $(s,ms\pm 3)$-core\\ partitions with distinct parts}
		\author{Metin Can Aydemir}
		\ead{can.aydemir@bilkent.edu.tr}
		\address{Department of Mathematics, Bilkent University, 06800 Ankara, T\"urkiye}
		\begin{abstract}
			Let $N(s,t)$ denote the number of $(s,t)$-core partitions with distinct parts. Since $N(s,t)$ is infinite for $(s,t)>1$, we introduce a finite count $\widetilde N(s,t)$ which agrees with $N(s,t)$ for $(s,t)=1$. We obtain generating functions and recurrence relations for $\widetilde N(s,ms\pm 2)$ and $\widetilde N(s,ms\pm 3)$, where $m\geq1$ for the plus sign and $m\geq2$ for the minus sign. For instance, the generating function for $\widetilde N(s,s+3)$ yields
			$$N(s,s+3)\sim\frac{\rho^2+\rho+2}{3\rho^2-1}\rho^{2s}\qquad (s\to\infty,\ 3\nmid s),$$
			where $\rho$ is the real root of $x^3-x-1=0$.
		\end{abstract}
		
	\end{frontmatter}
	
	\section{Introduction}
	
	A partition is an $s$-core if none of its hook lengths is divisible by $s$. A partition which is both an $s$-core and a $t$-core is called an $(s,t)$-core. Let $N(s,t)$ denote the number of $(s,t)$-core partitions with distinct parts, including the empty partition.
	
	Core partitions occur in the representation theory of the symmetric groups \cite{JamesKerber} and in the study of partition congruences \cite{GarvanKimStanton}. For relatively prime $s$ and $t$, Anderson \cite{Anderson} proved that the number of $(s,t)$-cores is
	$$\frac{1}{s+t}\binom{s+t}{s}.$$
	Olsson and Stanton \cite{OlssonStanton} determined the largest size of an $(s,t)$-core. Armstrong's conjecture \cite{Armstrong} on the average size was proved by Stanley and Zanello \cite{StanleyZanello} for $t=s+1$ and by Johnson \cite{Johnson} in general.
	
	For partitions with distinct parts, Amdeberhan \cite{Amdeberhan} conjectured that
	$$N(s,s+1)=F_{s+1},$$
	where $F_0=0$, $F_1=1$ and $F_n=F_{n-1}+F_{n-2}$ for $n\geq 2$. This was proved independently by Straub \cite{Straub} and Xiong \cite{XiongDistinct}. More generally, Straub \cite{Straub} counted the $(s,ms-1)$-core partitions with distinct parts. Nath and Sellers \cite{NathSellers} gave abacus proofs of these results and also counted the $(s,ms+1)$-core partitions with distinct parts.
	
	For odd $s$, Amdeberhan \cite[Conjecture 11.10]{Amdeberhan} and Straub \cite[Conjecture 5.1]{Straub} conjectured that
	$$N(s,s+2)=2^{s-1}.$$
	This was proved by Yan, Qin, Jin and Zhou \cite{Yan}. Other proofs were given by Baek, Nam and Yu \cite{BaekNamYu} and by Paramonov \cite{Paramonov}.
	
	The largest size and the moments of the size for $t=ms\pm1$ and $t=s+2$ were studied in \cite{XiongDistinct,XiongLargest,XiongZang,Yan,Zaleski,ZaleskiZeilberger}. Xiong and Yang \cite{XiongYang} determined the largest size for $t=s+3$ when $3\nmid s$. The general formula for the maximum size for arbitrary coprime $s$ and $t$ is later obtained \cite{Aydemir}. For partitions whose successive parts differ by at least $D$, see Aydemir \cite{Aydemir}, \c{S}ahin \cite{Sahin}, Kravitz \cite{Kravitz}, Pesikoff, Przybocki and Xia \cite{Pesikoff}, and Burson, Sisneros-Thiry and Straub \cite{Burson}.
	
	For $D=1$, the recurrence in \cite[Theorem 2]{Burson} applies to $t=ms\pm1$. For $t=ms\pm2$ and $ms\pm3$, the recurrences in \cite[Theorems 12 and 14]{Burson} count $s$-cores with distinct parts whose largest hook length is less than $t$. This condition need not hold for an $(s,t)$-core with distinct parts. For example, $(6,2,1)$ is a $(5,7)$-core with largest hook length $8$.
	
	In this paper we count partitions with distinct parts for
	$$t=ms+2,\quad ms-2,\quad ms+3,\quad ms-3,$$
	where $m$ is a positive integer. For the minus sign we assume that $m\geq 2$.
	
	If $(s,t)>1$, then $N(s,t)=\infty$. For example, every hook length of $(k,k-1,\ldots,1)$ is odd. Thus this partition is a $(2n,2n+2)$-core for every $k\geq1$. In order to treat all $s$ at once, we make the following definition.
	
	\begin{defn}\label{def:tilde}
		Let $d=(s,t)$. We denote by $\widetilde N(s,t)$ the number of $(s,t)$-core partitions with distinct parts in which every row whose largest hook length exceeds $\min\{s,t\}-d$ contains a hook length divisible by $d$.
	\end{defn}
	
	Clearly,
	$$\widetilde N(s,t)=\widetilde N(t,s),\qquad
	\widetilde N(s,t)=\begin{cases}
		N(s,t),&\text{if }(s,t)=1,\\
		1,&\text{if }s\mid t.
	\end{cases}$$
	For $s\leq t$ we show in Lemma \ref{lem:tilde} that this condition has a simple interpretation on the $s$-abacus. Each residue class modulo $d$ must contain an empty column. In particular, $\widetilde N(s,t)$ is finite. Moreover, if we classify the $(s,t)$-cores with distinct parts according to their occupied columns, then $\widetilde N(s,t)$ counts precisely the partitions in the finite classes. To include the term $s=1$ in all four series, we take $\widetilde N(1,t)=1$ also for $t\leq 0$.
	
	For $m=1$ and $m=2$ the first few values are
	$$\begin{array}{c|rrrrrrrrrr}
		s&1&2&3&4&5&6&7&8&9&10\\ \hline\noalign{\vskip 3pt}
		\widetilde N(s,s+2)&1&1&4&5&16&22&64&93&256&386\\
		\widetilde N(s,s+3)&1&3&1&8&18&17&50&101&126&291\\
		\widetilde N(s,2s+2)&1&1&6&8&38&57&245&393&1594&2673\\
		\widetilde N(s,2s+3)&1&4&1&15&41&47&171&414&655&1814\\
		\widetilde N(s,2s-2)&1&1&3&5&18&31&114&201&735&1322\\
		\widetilde N(s,2s-3)&1&1&1&5&16&17&64&161&244&694
	\end{array}$$
	
	The first row of the table is given by
	$$\sum_{s=1}^\infty\widetilde N(s,s+2)z^s
	=\frac{1}{2(1-2z)}-\frac{1}{2\sqrt{1-4z^2}}.$$
	Consequently,
	$$N(2n+1,2n+3)=2^{2n},\qquad
	\widetilde N(2n,2n+2)=2^{2n-1}-\frac12\binom{2n}{n}\quad(n\geq1).$$
	Thus the odd powers of $z$ give the formula of Yan, Qin, Jin and Zhou. More generally, since $(s,ms\pm r)=(s,r)$, the coefficients of $z^s$ in the four generating functions of Theorem \ref{thm:gf} give
	$$\begin{array}{ll}
		N(s,ms\pm2)&\text{if }2\nmid s\text{ and }ms\pm2>0,\\[2pt]
		N(s,ms\pm3)&\text{if }3\nmid s\text{ and }ms\pm3>0.
	\end{array}$$
	
	For a fixed positive integer $m$, let $C_n$ denote the $n$th Fuss-Catalan number of order $m$. Put
	$$C_n=\frac{1}{mn+1}\binom{(m+1)n}{n},\qquad
	f=f(q)=\sum_{n=0}^\infty C_nq^n=1+qf^{m+1}.$$
	For $m=1$, $C_n$ is the $n$th Catalan number. We denote the coefficient of $q^j$ in $F(q)$ by $[q^j]F(q)$.
	
	We define $H$, $B_+$ and $B_-$ by the second column of the following table. We verify the last column in Section \ref{sec:rec}.
	\begin{equation}\label{eq:series}
		\begin{array}{c|c|c}
			&\text{Generating function}&\text{Coefficient of }q^{n-1}\ (n\geq1)\\ \hline\noalign{\vskip 5pt}
			H&f+f^2+\cdots+f^m&\displaystyle\gamma_n=\frac{m}{n}\binom{(m+1)(n-1)}{n-1}\\[8pt]
			B_+&\displaystyle\frac{(m+1)f^{m+1}}{m+1-mf}&\displaystyle u_n=\binom{(m+1)n}{n}\\[9pt]
			B_-&\displaystyle\frac{(mf-1)f^m}{m+1-mf}&\displaystyle v_n=\binom{(m+1)n-2}{n}
		\end{array}
	\end{equation}
	
	\begin{theorem}\label{thm:gf}
		Let $m\geq1$ for the plus sign and $m\geq2$ for the minus sign. For $q=z^2$, we have
		\begin{align}
			\sum_{s=1}^\infty\widetilde N(s,ms+2)z^s&=\frac{z+z^3B_+}{1-z-z^2H},\label{eq:twoplus}\\
			\sum_{s=1}^\infty\widetilde N(s,ms-2)z^s&=\frac{z+z^3(B_--f^m)}{1-z-z^2H}.\label{eq:twominus}
		\end{align}
		For $q=z^3$, we have
		\begin{align}
			\sum_{s=1}^\infty\widetilde N(s,ms+3)z^s
			&=\frac{z+z^2\big(2(1-z+z^2)B_+-(1-z)f^{m+1}-H\big)}{1-z-z^2H},\label{eq:threeplus}\\
			\sum_{s=1}^\infty\widetilde N(s,ms-3)z^s
			&=\frac{z+z^2\big(2(1-z+z^2)B_--H\big)}{1-z-z^2H}.\label{eq:threeminus}
		\end{align}
	\end{theorem}
	
	The denominators in Theorem \ref{thm:gf} are all of the form $1-z-z^2H(z^r)$. This gives the following recurrence.
	
	\begin{theorem}\label{thm:rec}
		Let $m\geq1$ for the plus sign and $m\geq2$ for the minus sign. Let $r=2$ or $3$ and $a_s=\widetilde N(s,ms\pm r)$. With $a_1=1$ and $a_j=0$ for $j\leq 0$, we have, for $s\geq 2$,
		\begin{equation}\label{eq:rec}
			a_s=a_{s-1}+\sum_{k\geq0}\gamma_{k+1}a_{s-2-rk}+\theta_s.
		\end{equation}
		For $r=2$ and $n\geq1$,
		$$\theta_{2n}=0,\qquad
		\theta_{2n+1}=\begin{cases}
			u_n,&t=ms+2,\\[3pt]
			\displaystyle\frac{mn-2}{mn-1}v_n,&t=ms-2.
		\end{cases}$$
		For $r=3$ and $n\geq1$,
		$$\begin{array}{c|ccc}
			t&\theta_{3n-1}&\theta_{3n}&\theta_{3n+1}\\ \hline\noalign{\vskip 3pt}
			ms+3&2u_n-C_n-\gamma_n&C_n-2u_n&2u_n\\
			ms-3&2v_n-\gamma_n&-2v_n&2v_n
		\end{array}$$
	\end{theorem}
	
	Since $\gamma_1=m$, the first two terms on the right of \eqref{eq:rec} are $a_{s-1}+ma_{s-2}$. For comparison, the corresponding sequences for $t=ms\pm1$ satisfy $a_s=a_{s-1}+ma_{s-2}$ for $s\geq3$ \cite{Straub,NathSellers}.
	
	\section{The abacus criterion}\label{sec:abacus}
	
	Let $\lambda=(\lambda_1,\ldots,\lambda_\ell)$ be a partition, where $\lambda_1\geq\cdots\geq\lambda_\ell>0$. The hook length of a cell in the Young diagram of $\lambda$ is one plus the number of cells to its right in the same row and below it in the same column. The hook lengths in the first column form the beta-set
	$$\beta(\lambda)=\{\lambda_i+\ell-i:1\leq i\leq\ell\}.$$
	If $\beta(\lambda)=\{b_1,\ldots,b_\ell\}$, where $b_1>\cdots>b_\ell$, then $\lambda_i=b_i-\ell+i$. Thus $\lambda$ has distinct parts if and only if $\beta(\lambda)$ contains no two consecutive integers.
	
	We use the abacus criterion \cite[Section 2.7]{JamesKerber}, \cite[Lemma 2.1]{XiongDistinct}
	\begin{equation}\label{eq:criterion}
		\lambda\text{ is an }s\text{-core}\quad\Longleftrightarrow\quad
		b-s\in\beta(\lambda)\text{ whenever }b\in\beta(\lambda)\text{ and }b\geq s.
	\end{equation}
	In particular, an $s$-core has no multiple of $s$ in its beta-set. For $0\leq v<s$ we place the elements of $\beta(\lambda)$ congruent to $v$ modulo $s$ in column $v$ of the abacus. If $x_v$ is the number of elements in this column, then
	\begin{equation}\label{eq:columns}
		x_0=0,\qquad \beta(\lambda)=\bigcup_{v=1}^{s-1}\{v+ks:0\leq k<x_v\}.
	\end{equation}
	We call $x_v$ the height of column $v$. The column is occupied if $x_v>0$ and empty otherwise. Subscripts are taken modulo $s$. Figure \ref{fig:abacus} gives an example.
	
	\begin{figure}[ht]
		\centering
		\begin{tikzpicture}[x=13mm,y=4.2mm]
			\foreach \cy in {0,1,2} \foreach \cx in {0,...,4} {
				\pgfmathtruncatemacro{\cn}{\cx+5*\cy}
				\node[font=\footnotesize] at (\cx,-\cy) {$\cn$};
			}
			\foreach \cx/\cy in {1/0,3/0,1/1} \draw (\cx,-\cy) ellipse (2.6mm and 1.9mm);
			\draw (-0.5,0.55)--(4.5,0.55);
			\foreach \cx/\ch in {0/0,1/2,2/0,3/1,4/0} \node[font=\footnotesize] at (\cx,1.15) {$x_{\cx}=\ch$};
		\end{tikzpicture}
		\caption{The abacus of the $5$-core $\lambda=(4,2,1)$ with $\beta(\lambda)=\{1,3,6\}$. Columns $1$ and $3$ are occupied.}\label{fig:abacus}
	\end{figure}
	
	\begin{lemma}\label{lem:tilde}
		Let $s\leq t$ and $d=(s,t)$. An $(s,t)$-core partition with distinct parts is counted by $\widetilde N(s,t)$ if and only if each residue class modulo $d$ contains an empty column of the $s$-abacus. In particular, $\widetilde N(s,t)$ is finite.
	\end{lemma}
	\begin{proof}
		By \cite[proof of Proposition 7]{Paramonov}, the hook lengths in the row beginning with hook length $b$ are
		$$\{b-y:0\leq y<b,\ y\notin\beta(\lambda)\}.$$
		Thus none of them is divisible by $d$ if and only if all the nonnegative integers less than $b$ and congruent to $b$ modulo $d$ belong to $\beta(\lambda)$. Since $0\notin\beta(\lambda)$, such a row with $b>s-d$ exists if and only if
		$$i,i+d,\ldots,i+s-d\in\beta(\lambda)
		\qquad\text{for some }1\leq i<d.$$
		These are precisely the entries in the first row of the $s$-abacus in the columns congruent to $i$ modulo $d$. Thus the row condition holds if and only if at least one column in each residue class is empty.
		
		For $0\leq v<s$, put $k=\lceil(t-v)/s\rceil$. Then $v+ks-t$ is the least nonnegative residue of $v-t$ modulo $s$. Thus, by \eqref{eq:criterion}, an $s$-core is a $t$-core if and only if
		$$x_v\leq x_{v-t}+\left\lceil\frac{t-v}{s}\right\rceil\qquad(0\leq v<s).$$
		One of the $s/d$ columns
		$$v,\ v-t,\ v-2t,\ \ldots,\ v-(s/d-1)t$$
		is empty. Iterating the inequality up to the first empty column gives $x_v\leq (s/d-1)\lceil t/s\rceil$ for every $v$. Hence there are only finitely many choices for the heights.
	\end{proof}
	
	If all the columns in one residue class are occupied, we may increase their heights by one. Indeed, since $v$ and $v-t$ are in the same residue class modulo $d$, both sides of each of the above inequalities increase by one or remain unchanged. The occupied columns are unchanged, so the parts are still distinct. Repetition gives infinitely many partitions.
	
	Thus, for $s\leq t$, we may classify the $(s,t)$-cores with distinct parts according to their occupied columns. Then $\widetilde N(s,t)$ counts the partitions in the finite classes.
	
	\section{Column heights and runs}\label{sec:runs}
	
	Let $r=2$ or $3$. We first consider $s>r$, so that $s\leq ms\pm r$. The cases $s\leq r$ will be considered separately in Section \ref{sec:gf}. For $t=ms+r$ we retain the order of the columns in \eqref{eq:columns}. For $t=ms-r$ we number them in the reverse order
	$$0,\ s-1,\ s-2,\ldots,1.$$
	Thus $x_v$ now denotes the height of the column of residue $v$ for the plus sign and of residue $-v$ for the minus sign.
	
	\begin{defn}
		A subset $S$ of $\mathbb Z/s\mathbb Z$ is called \emph{admissible} if
		$$0\notin S,\qquad S\cap(S+1)=\emptyset$$
		and $S$ contains no complete residue class modulo $(s,r)$. A \emph{run} of $S$ is a maximal string $v,v+r,\ldots,v+(L-1)r$ of elements of $S$.
	\end{defn}
	
	Since adding $r$ repeatedly to $v$ gives all the residues congruent to $v$ modulo $(s,r)$, each element of an admissible set belongs to exactly one run.
	
	For related abacus criteria, see \cite[Proposition 4.1]{Constantin} and \cite[Propositions 13 and 14]{Paramonov}.
	
	\begin{lemma}\label{lem:columns}
		An $s$-core is counted by $\widetilde N(s,ms\pm r)$ if and only if $S=\{v:x_v>0\}$ is admissible and
		\begin{equation}\label{eq:heights}
			0\leq x_v\leq x_{v-r}+c_v\qquad(1\leq v<s),
		\end{equation}
		where
		$$\begin{array}{c|ccc}
			c_v&1\leq v<r&v=r&r<v<s\\ \hline\noalign{\vskip 3pt}
			t=ms+r&m+1&m&m\\
			t=ms-r&m-1&m-1&m
		\end{array}$$
	\end{lemma}
	\begin{proof}
		Let $\rho_v$ be the least nonnegative residue of $v$ or $-v$ according as $t=ms+r$ or $ms-r$. For $0\leq k<x_v$ we have
		$$(\rho_v+ks)-t=\rho_{v-r}+(k-c_v)s.$$
		Indeed, for the plus sign we add $s$ to $v-r$ when $v<r$. For the minus sign we subtract $s$ from $s-v+r$ when $v\leq r$. This gives the entries in the table. If $k<c_v$ the difference is negative. Otherwise \eqref{eq:criterion} for $t$ requires $k-c_v<x_{v-r}$. Taking $k=x_v-1$ when $x_v>0$ gives \eqref{eq:heights}, and conversely these inequalities suffice.
		
		Since $x_0=0$, the parts are distinct if and only if $S\cap(S+1)=\emptyset$. Moreover, $(s,ms\pm r)=(s,r)$, so Lemma \ref{lem:tilde} gives the remaining condition for admissibility, namely that $S$ contains no complete residue class modulo $(s,r)$.
	\end{proof}
	
	Let $a+r,\ldots,a+Lr$ be a run and put $h_i=x_{a+ir}$ for $0\leq i\leq L$. Since $a\notin S$, we have
	$$h_0=0,\qquad 1\leq h_i\leq h_{i-1}+c_{a+ir}\qquad(1\leq i\leq L).$$
	The heights on different runs may be chosen independently. Moreover, if $r=3$, columns $1$ and $2$ cannot both be occupied. Thus among columns $1,\ldots,r-1$ at most one is occupied. For the minus sign we must also consider column $r$. Here \eqref{eq:heights} reads
	$$x_r\leq x_0+m-1=m-1.$$
	We will first allow $x_r\leq m$ for both signs. For the minus sign it will then suffice to remove the choices with $x_r=m$.
	
	Let $R_L$ be the number of positive integer solutions $(h_1,\ldots,h_L)$ of
	\begin{equation}\label{eq:ordinary}
		h_0=0,\qquad 1\leq h_i\leq h_{i-1}+m\qquad(1\leq i\leq L).
	\end{equation}
	We take $R_0=1$. For $1\leq p\leq L$, if only the $p$th inequality is changed to
	$$1\leq h_p\leq h_{p-1}+m\pm1,$$
	we denote the number of solutions by $D_{L,p}^\pm$. For example, when $L=3$ and $p=2$, $D^+_{3,2}$ counts the solutions of
	$$1\leq h_1\leq m,\qquad 1\leq h_2\leq h_1+m+1,\qquad 1\leq h_3\leq h_2+m.$$
	
	\begin{lemma}\label{lem:run}
		We have
		\begin{align}
			R_L&=[q^L]f^m,\label{eq:R}\\
			D^+_{L,p}&=\sum_{i=p-1}^L R_iC_{L-i},\qquad
			D^-_{L,p}=R_L-\sum_{i=p-1}^{L-1}R_iR_{L-1-i}.\label{eq:D}
		\end{align}
		In particular,
		\begin{equation}\label{eq:D1}
			D^\pm_{L,1}=[q^L]f^{m\pm1}.
		\end{equation}
		Furthermore, with $B_+$ and $B_-$ as in \eqref{eq:series},
		\begin{equation}\label{eq:sumD}
			\sum_{L=1}^\infty q^{L-1}\sum_{p=1}^L D^\pm_{L,p}=f^m B_\pm.
		\end{equation}
	\end{lemma}
	\begin{proof}
		We first show that the number of sequences of positive integers satisfying
		$$h_1\leq k,\qquad h_i\leq h_{i-1}+m\qquad(2\leq i\leq L)$$
		is $[q^L]f^k$ for every $k\geq0$. This is clear for $L=0$. If $h_1=j$, then by induction the remaining $L-1$ terms can be chosen in $[q^{L-1}]f^{j+m}$ ways. Since $f-1=qf^{m+1}$, the required number for $L\geq1$ is
		$$[q^{L-1}]\sum_{j=1}^k f^{j+m}
		=[q^{L-1}]f^{m+1}\frac{f^k-1}{f-1}
		=[q^L](f^k-1)=[q^L]f^k.$$
		Taking $k=m$ and $k=m\pm1$ gives \eqref{eq:R} and \eqref{eq:D1}, respectively.
		
		For a fixed choice of $h_1,\ldots,h_{p-1}$ satisfying \eqref{eq:ordinary}, let $h=h_{p-1}$, where $h=0$ if $p=1$. The number of ways of choosing the next $j$ terms is $[q^j]f^{h+m}$ for the original inequality at $p$ and $[q^j]f^{h+m\pm1}$ for the modified one. Thus, including $j=0$, we have
		$$\begin{array}{c|c}
			\text{inequality at }p&\text{generating function}\\ \hline\noalign{\vskip 3pt}
			h_p\leq h+m&f^{h+m}\\
			h_p\leq h+m\pm1&f^{h+m\pm1}
		\end{array}$$
		In either case, the ratio $f^{h+m\pm1}/f^{h+m}=f^{\pm1}$ is independent of $h$. Since the first $p-1$ terms contribute $q^{p-1}$, summing over all choices of these terms gives
		\begin{equation}\label{eq:prefix}
			R_{p-1}q^{p-1}+\sum_{L=p}^\infty D^\pm_{L,p}q^L
			=f^{\pm1}\sum_{i=p-1}^\infty R_iq^i.
		\end{equation}
		The term $R_{p-1}q^{p-1}$ on the left counts the sequences which end at $p-1$, before the modified inequality occurs.
		
		For $L\geq p$, the coefficient of $q^L$ on the left of \eqref{eq:prefix} is $D^\pm_{L,p}$. For the plus sign, $f=\sum_{j\geq0}C_jq^j$ gives
		$$\begin{aligned}
			D^+_{L,p}
			&=[q^L]\left(\sum_{i=p-1}^\infty R_iq^i\right)
			\left(\sum_{j=0}^\infty C_jq^j\right)\\
			&=\sum_{\substack{i\geq p-1,\ j\geq0\\i+j=L}}R_iC_j
			=\sum_{i=p-1}^{L}R_iC_{L-i}.
		\end{aligned}$$
		For the minus sign, dividing $f=1+qf^{m+1}$ by $f$ and using \eqref{eq:R} gives
		$$\frac1f=1-qf^m=1-\sum_{j=0}^\infty R_jq^{j+1}.$$
		The constant term of $1/f$ contributes $R_L$. A term $-R_jq^{j+1}$ contributes to the coefficient of $q^L$ only when $i+j+1=L$. Thus
		$$\begin{aligned}
			D^-_{L,p}
			&=[q^L]\left(\sum_{i=p-1}^\infty R_iq^i\right)
			\left(1-\sum_{j=0}^\infty R_jq^{j+1}\right)\\
			&=R_L-\sum_{\substack{i\geq p-1,\ j\geq0\\i+j+1=L}}R_iR_j
			=R_L-\sum_{i=p-1}^{L-1}R_iR_{L-1-i}.
		\end{aligned}$$
		This gives \eqref{eq:D}. When we sum \eqref{eq:prefix} over $p\geq1$, the term $R_Lq^L$ occurs on the right for $1\leq p\leq L+1$. Since $\sum_{L\geq0}R_Lq^L=f^m$, we obtain
		$$\begin{aligned}
			f^m+\sum_{L=1}^\infty q^L\sum_{p=1}^L D^\pm_{L,p}
			&=f^{\pm1}\sum_{L=0}^\infty(L+1)R_Lq^L\\
			&=f^{\pm1}(qf^m)'.
		\end{aligned}$$
		Differentiating $f=1+qf^{m+1}$ gives $f'=f^{m+2}/(m+1-mf)$. Since $qf^m=1-1/f$, we obtain
		$$f^{\pm1}(qf^m)'=f^m\frac{f^{\pm1}}{m+1-mf}
		=f^m(1+qB_\pm),$$
		which proves \eqref{eq:sumD}.
	\end{proof}
	
	\section{A parametrization of admissible sets}\label{sec:sum}
	
	Let $S$ be a nonempty admissible set with runs of lengths $L_1,\ldots,L_k$. As in Section \ref{sec:runs}, we first take $c_r=m$ for both signs. If none of $1,\ldots,r-1$ belongs to $S$, the number of choices of heights is
	$$R_{L_1}R_{L_2}\cdots R_{L_k}.$$
	If one of these columns is the $p$th column in the $j$th run, the number is
	$$R_{L_1}\cdots R_{L_{j-1}}D^\pm_{L_j,p}R_{L_{j+1}}\cdots R_{L_k}.$$
	Thus we need to know where the columns $1,\ldots,r-1$ occur in the runs.
	
	We place $0,1,\ldots,s-1$ clockwise on a circle and mark the elements of $S$. The distance from one mark to the next is at least $2$. If $v$ and $v+r$ are marked, no intervening column can be marked, since $r=2$ or $3$. It follows that the marks in a run are precisely the successive marks at distance $r$.
	
	We cut the circle immediately after each mark whose distance to the next mark is different from $r$. For a single mark we take this distance to be $s$. There is at least one cut, since otherwise $S$ would contain a complete residue class modulo $(s,r)$.
	
	Each piece consists of one run and the unmarked columns preceding it. We denote such a piece by $(g,L)$, where $L$ is the number of marks and $g$ is the distance from the preceding mark to its first mark. Thus
	$$\underbrace{\circ\ \cdots\ \circ}_{g-1}\ \bullet\
	\underbrace{\circ\ \cdots\ \circ}_{r-1}\ \bullet\ \cdots\
	\underbrace{\circ\ \cdots\ \circ}_{r-1}\ \bullet,\qquad
	g\geq2,\quad g\ne r,\quad L\geq1.$$
	The length of the piece is therefore $(g-1)+L+(r-1)(L-1)=g+r(L-1)$.
	
	We number the pieces clockwise, starting with the one containing $0$. In Figure \ref{fig:circle} the first piece begins at $13$. There are three unmarked columns $13,0,1$ before the run $2,5$. Thus $(g,L)=(4,2)$ and $0$ is in the second position.
	
	\begin{figure}[ht]
		\centering
		\begin{tikzpicture}
			\draw[gray] (0,0) circle (1.32);
			\foreach \j in {0,...,13} {
				\pgfmathsetmacro{\a}{90-\j*360/14}
				\node[font=\footnotesize] at (\a:1.62) {$\j$};
				\draw[fill=white] (\a:1.32) circle (1.9pt);
			}
			\foreach \j in {2,5,7,12} {
				\pgfmathsetmacro{\a}{90-\j*360/14}
				\fill (\a:1.32) circle (2.3pt);
			}
			\foreach \j in {5,7,12} {
				\pgfmathsetmacro{\a}{90-(\j+0.5)*360/14}
				\draw[thick] (\a:1.10)--(\a:1.51);
			}
			\node at (0,0.18) {$s=14$};
			\node at (0,-0.23) {$r=3$};
			\node[anchor=west] at (2.15,0) {$\begin{array}{c|c|c}
					(g,L)&\text{columns}&\text{marks}\\ \hline\noalign{\vskip 4pt}
					(4,2)&13,0,1,2,3,4,5&2,5\\[3pt]
					(2,1)&6,7&7\\[3pt]
					(5,1)&8,9,10,11,12&12
				\end{array}$};
		\end{tikzpicture}
		\caption{The cuts and the three pieces for $S=\{2,5,7,12\}$.}\label{fig:circle}
	\end{figure}
	
	Conversely, an ordered list of pieces of total length $s$ and a choice of an unmarked position for $0$ in the first piece determine all the labels in clockwise order. The marks are nonadjacent. If they contained a complete residue class modulo $(s,r)$, we would have $r\mid s$ and every position outside that class would be adjacent to a mark in it. Thus all the distances would be $r$, contrary to $g\ne r$. The cuts recover the original list, so each nonempty admissible set occurs exactly once.
	
	For example, let $s=11$, $r=3$ and suppose that there is just one piece $(2,4)$. The position of $0$ can be any unmarked position in the piece. Two choices are
	$$\begin{array}{c|ccccccccccc}
		\text{position}&1&2&3&4&5&6&7&8&9&10&11\\ \hline
		&\circ&\bullet&\circ&\circ&\bullet&\circ&\circ&\bullet&\circ&\circ&\bullet\\
		\text{column}&0&1&2&3&4&5&6&7&8&9&10\\
		\text{column}&2&3&4&5&6&7&8&9&10&0&1
	\end{array}$$
	For $t=s+3$, column $1$ is the first mark in the first case and the fourth mark in the second. By \eqref{eq:D} the numbers of choices are $D^+_{4,1}=42$ and $D^+_{4,4}=19$, respectively.
	
	\begin{lemma}\label{lem:first}
		Let $c_r=m$. If the first piece is $(g,L)$, let $W^\pm_{g,L}$ denote the number of ways of choosing the position of $0$ and the heights in this piece. Then
		\begin{equation}\label{eq:first}
			W^\pm_{g,L}=\begin{cases}
				\displaystyle (g-r)R_L+(r-1)\sum_{p=1}^L D^\pm_{L,p},&g>r,\\[7pt]
				\displaystyle 2\sum_{p=1}^L D^\pm_{L,p}-D^\pm_{L,1},&g=2,\quad r=3.
			\end{cases}
		\end{equation}
		Each subsequent piece with $L$ marks has $R_L$ choices of heights.
	\end{lemma}
	\begin{proof}
		Only the first mark after $0$ can belong to $\{1,\ldots,r-1\}$. Since each piece ends in a mark, this mark belongs to the first piece.
		
		If $g>r$, then for each $1\leq p\leq L$ we may place $0$ at any of the $r-1$ positions immediately preceding the $p$th mark. Each of these choices gives $D^\pm_{L,p}$ possibilities. There remain $(g-1)-(r-1)=g-r$ positions before the first mark. For each of them none of $1,\ldots,r-1$ is marked, giving $R_L$ possibilities.
		
		If $g=2$ and $r=3$, only one position is available before the first mark and two before each of the others. In this case
		$$W^\pm_{2,L}=D^\pm_{L,1}+2\sum_{p=2}^L D^\pm_{L,p}
		=2\sum_{p=1}^L D^\pm_{L,p}-D^\pm_{L,1},$$
		as asserted in \eqref{eq:first}.
	\end{proof}
	
	\section{Generating functions}\label{sec:gf}
	
	For a fixed choice of sign, we continue to take $c_r=m$ and put $q=z^r$. Since a piece $(g,L)$ consists of $g+r(L-1)$ columns, it contributes $z^gq^{L-1}$. By Lemma \ref{lem:first}, the generating functions for the piece containing $0$ and for each subsequent piece are, respectively,
	\begin{equation}\label{eq:TU}
		\begin{aligned}
			T(z)&=\sum_{\substack{g\geq2\\g\ne r}}\sum_{L=1}^\infty W^\pm_{g,L}z^gq^{L-1},\\
			U(z)&=\sum_{\substack{g\geq2\\g\ne r}}\sum_{L=1}^\infty R_Lz^gq^{L-1}.
		\end{aligned}
	\end{equation}
	For $k\geq1$, the contribution of an ordered list $(g_1,L_1),\ldots,(g_k,L_k)$ is
	$$W^\pm_{g_1,L_1}z^{g_1}q^{L_1-1}
	\prod_{j=2}^k R_{L_j}z^{g_j}q^{L_j-1},\qquad
	s=\sum_{j=1}^k\big(g_j+r(L_j-1)\big).$$
	Summing over the ordered lists of $k$ pieces gives $T(z)U(z)^{k-1}$. The empty set contributes $z^s$ for each $s\geq1$. Thus the generating function is
	\begin{equation}\label{eq:sum}
		\frac{z}{1-z}+T(z)\sum_{k=1}^\infty U(z)^{k-1}
		=\frac{z}{1-z}+\frac{T(z)}{1-U(z)}.
	\end{equation}
	For $s>r$, the coefficient of $z^s$ gives $\widetilde N(s,ms+r)$ for the plus sign. For the minus sign we still have to exclude the choices with $x_r=m$.
	
	We first evaluate $T(z)$ and $U(z)$. By \eqref{eq:R} and \eqref{eq:sumD},
	\begin{equation}\label{eq:basic}
		\sum_{L=1}^\infty R_Lq^{L-1}=\frac{f^m-1}{q}=f^mH,\qquad
		\sum_{L=1}^\infty q^{L-1}\sum_{p=1}^L D^\pm_{L,p}=f^m B_\pm.
	\end{equation}
	Here $qH=1-f^{-m}$ follows on multiplying $f+\cdots+f^m$ by $(f-1)/f^{m+1}$. Also, by \eqref{eq:D1},
	\begin{equation}\label{eq:initial}
		\begin{aligned}
			\sum_{L=1}^\infty (D^+_{L,1}-R_L)q^{L-1}
			&=\frac{f^{m+1}-f^m}{q}=f^{2m+1},\\
			\sum_{L=1}^\infty (R_L-D^-_{L,1})q^{L-1}
			&=\frac{f^m-f^{m-1}}{q}=f^{2m}.
		\end{aligned}
	\end{equation}
	The second series counts the solutions of \eqref{eq:ordinary} with $h_1=m$.
	
	\begin{proof}[Proof of \eqref{eq:twoplus} and \eqref{eq:twominus}]
		Let $r=2$. Since $g\geq3$, we have
		$$\sum_{g=3}^\infty z^g=\frac{z^3}{1-z},\qquad
		\sum_{g=3}^\infty(g-2)z^g=\frac{z^3}{(1-z)^2}.$$
		Substituting the first expression in \eqref{eq:first} into \eqref{eq:TU} and using \eqref{eq:basic}, we obtain
		\begin{equation}\label{eq:TUtwo}
			U(z)=\frac{z^3f^mH}{1-z},\qquad
			T(z)=\frac{z^3f^m B_\pm}{1-z}+\frac{z^3f^m H}{(1-z)^2}.
		\end{equation}
		\begin{samepage}
			For the minus sign suppose that $x_2=m$. Then column $1$ is empty. Column $2$ is the first mark of its run since column $0$ is empty. For each $g\geq3$ there is just one position for $0$, two places before this mark. By \eqref{eq:initial} we must therefore subtract
			$$\frac{z^3}{1-z}f^{2m}$$
			from $T(z)$. In other words, for the minus sign $B_-$ in \eqref{eq:TUtwo} is replaced by $B_--f^m$.
		\end{samepage}
		
		Since $f^{-m}=1-z^2H$, we have
		$$\frac{(1-z)(1-U(z))}{f^m}
		=(1-z)(1-z^2H)-z^3H=1-z-z^2H.$$
		Substituting in \eqref{eq:sum} gives, for the plus sign,
		$$\frac{z}{1-z}+\frac{z^3B_++z^3H/(1-z)}{1-z-z^2H}
		=\frac{z+z^3B_+}{1-z-z^2H}.$$
		The same calculation with $B_--f^m$ gives \eqref{eq:twominus}. The coefficients of $z$ and $z^2$ in both series are $1$, as required for $s=1,2$.
		
		Finally, $1-z-z^2H=f^{-m}-z$ and $1+z^2B_+=f/(m+1-mf)$ give
		$$\frac{z+z^3B_+}{1-z-z^2H}=\frac{zf^{m+1}}{(1-zf^m)(m+1-mf)}.$$
		For $m=1$ substituting $f=(1-\sqrt{1-4z^2})/(2z^2)$ gives the generating function for $\widetilde N(s,s+2)$ in the Introduction.
	\end{proof}
	
	\begin{proof}[Proof of \eqref{eq:threeplus} and \eqref{eq:threeminus}]
		Let $r=3$. In this case $g=2$ or $g\geq4$. Thus
		$$\sum_{\substack{g\geq2\\g\ne3}}z^g=z^2+\frac{z^4}{1-z},\qquad
		\sum_{g=4}^\infty(g-3)z^g=\frac{z^4}{(1-z)^2}.$$
		Separating the terms with $g=2$ in \eqref{eq:TU} and using \eqref{eq:first} and \eqref{eq:basic}, we obtain
		\begin{align}
			U(z)&=\left(z^2+\frac{z^4}{1-z}\right)f^m H,\label{eq:Uthree}\\
			T(z)&=2\left(z^2+\frac{z^4}{1-z}\right)f^m B_\pm
			+\frac{z^4f^m H}{(1-z)^2}
			-z^2\sum_{L=1}^\infty D^\pm_{L,1}q^{L-1}.\label{eq:Tthree}
		\end{align}
		The last term in \eqref{eq:Tthree} occurs because for $g=2$ only one position is available before the first mark.
		
		For the plus sign, \eqref{eq:basic} and \eqref{eq:initial} give
		$$\sum_{L=1}^\infty D^+_{L,1}q^{L-1}=f^m H+f^{2m+1}.$$
		
		For the minus sign we must exclude the choices with $x_3=m$. In this case column $2$ is empty, but column $1$ may be occupied. We claim that the generating function for the choices to be excluded is
		\begin{equation}\label{eq:subtract}
			\frac{z^2f^{2m}}{1-U(z)}
		\end{equation}
		in degrees $s>3$.
		
		Indeed, if $x_3=m$, then $x_2=x_4=0$. Since the column preceding $1$ in steps of $3$ is $s-2$, increasing $x_1$ by one while keeping all other heights fixed gives the bijection
		$$\{0,1,\ldots,x_{s-2}+m-1\}
		\ \xrightarrow{\quad x_1\mapsto x_1+1\quad}\
		\{1,2,\ldots,x_{s-2}+m\}.$$
		Column $1$ has empty neighbours and the inequality for $x_4$ is automatic since $x_4=0$. If $3\mid s$, the empty column $4$ is in the same residue class as $1$ modulo $3$. If $3\nmid s$, column $0$ is empty. Thus the new set of marks is admissible. Subtracting $1$ from the new height of column $1$ recovers the original choice.
		
		We are left with the ordinary inequalities \eqref{eq:ordinary} on every run, with columns $1$ and $3$ occupied and $x_3=m$. By starting the list immediately after column $1$, we obtain a first piece $(2,L)$ whose first mark is $3$. Conversely, if we label the first mark $3$, the columns of the list are $2,3,\ldots,s-1,0,1$, in this order. The last mark is therefore $1$ and $0$ is the penultimate column of the last piece. Thus the first piece contributes
		$$z^2\sum_{L=1}^\infty (R_L-D^-_{L,1})q^{L-1}=z^2 f^{2m}.$$
		Each subsequent piece contributes $U(z)$, so summing over their number gives $z^2f^{2m}/(1-U(z))$, as claimed in \eqref{eq:subtract}.
		
		Subtracting \eqref{eq:subtract} from \eqref{eq:sum} amounts to replacing the sum in the last term of \eqref{eq:Tthree} by
		$$\sum_{L=1}^\infty D^-_{L,1}q^{L-1}+f^{2m}
		=\sum_{L=1}^\infty R_Lq^{L-1}=f^m H.$$
		
		Since $f^{-m}=1-z^3H$, it follows from \eqref{eq:Uthree} that
		$$\begin{aligned}
			\frac{(1-z)(1-U(z))}{f^m}
			&=(1-z)(1-z^3H)-z^2(1-z+z^2)H\\
			&=1-z-z^2H.
		\end{aligned}$$
		On substituting \eqref{eq:Tthree} in \eqref{eq:sum}, the terms common to both numerators simplify to
		$$\frac{z(1-z-z^2H)}{1-z}+\frac{z^4H}{1-z}-z^2(1-z)H=z-z^2H.$$
		To this we add
		$$\begin{cases}
			2z^2(1-z+z^2)B_+-z^2(1-z)f^{m+1},&t=ms+3,\\
			2z^2(1-z+z^2)B_-,&t=ms-3.
		\end{cases}$$
		This proves \eqref{eq:threeplus} and \eqref{eq:threeminus} for $s>3$.
		
		For $s=1$ and $s=3$ the required coefficient is $1$. For $s=2$ and $t$ odd the beta-sets are
		$$\{1,3,\ldots,2j-1\},\qquad 0\leq j\leq(t-1)/2.$$
		Consequently $\widetilde N(2,2m+3)=m+2$ and $\widetilde N(2,2m-3)=m-1$. These agree with the coefficients of $z$, $z^2$ and $z^3$ in the two series, which begin with
		$$z+(m+2)z^2+z^3+\cdots,\qquad z+(m-1)z^2+z^3+\cdots,$$
		respectively.
	\end{proof}
	
	\section{Recurrence relations}\label{sec:rec}
	
	\begin{proof}[Proof of Theorem \ref{thm:rec}]
		We first verify that
		\begin{equation}\label{eq:coefficients}
			H=\sum_{n=1}^\infty\gamma_nq^{n-1},\qquad
			B_+=\sum_{n=1}^\infty u_nq^{n-1},\qquad
			B_-=\sum_{n=1}^\infty v_nq^{n-1}.
		\end{equation}
		By the generalized binomial series identities \cite[(5.60) and (5.61)]{GKP},
		\begin{align}
			[q^n]f^j&=\frac{j}{(m+1)n+j}\binom{(m+1)n+j}{n},\label{eq:powers}\\
			[q^n]\frac{f^{j+1}}{m+1-mf}&=\binom{(m+1)n+j}{n}.\label{eq:central}
		\end{align}
		We use \eqref{eq:powers} for $n\geq0$ and $j\geq1$. Taking $j=0,-2$ in \eqref{eq:central} and using
		$$1+qB_+=\frac{f}{m+1-mf},\qquad
		1+qB_-=\frac{1}{f(m+1-mf)}$$
		gives the two expansions for $B_+$ and $B_-$. Since $qH=1-f^{-m}$, it follows that
		$$(qH)'=mf^{-m-1}f'=\frac{mf}{m+1-mf}=m(1+qB_+).$$
		Comparison of coefficients gives the expansion for $H$.
		
		Let $q=z^r$. Since $H=\sum_{k\geq0}\gamma_{k+1}z^{rk}$, we have
		$$[z^s]\left((1-z-z^2H)\sum_{j=1}^\infty a_jz^j\right)
		=a_s-a_{s-1}-\sum_{k\geq0}\gamma_{k+1}a_{s-2-rk}.$$
		It remains to read off the coefficients of the numerators.
		
		For $r=2$ the numerators contain only odd powers of $z$. The coefficient of $z^{2n+1}$ for $n\geq1$ is $u_n$ in \eqref{eq:twoplus}. In \eqref{eq:twominus}, by \eqref{eq:powers}, it is
		$$v_n-[q^{n-1}]f^m
		=v_n-\frac{m}{(m+1)n-1}\binom{(m+1)n-1}{n-1}
		=\frac{mn-2}{mn-1}v_n.$$
		
		For $r=3$, the terms in the numerator of \eqref{eq:threeplus} other than $z$ are
		$$\begin{aligned}
			&2z^2(1-z+z^2)B_+-z^2(1-z)f^{m+1}-z^2H\\
			&\qquad=\sum_{n=1}^\infty\big(2u_n(1-z+z^2)-C_n(1-z)-\gamma_n\big)z^{3n-1},
		\end{aligned}$$
		since $f^{m+1}=(f-1)/q$. For \eqref{eq:threeminus} the corresponding sum is
		$$\sum_{n=1}^\infty\big(2v_n(1-z+z^2)-\gamma_n\big)z^{3n-1}.$$
		Comparing coefficients of $z^{3n-1}$, $z^{3n}$ and $z^{3n+1}$ gives the two rows of the table in Theorem~\ref{thm:rec}.
	\end{proof}
	
	\section{Concluding remarks}
	
	\begin{remark}
		For $t=ms+1$ the column inequalities are $x_v\leq x_{v-1}+m$. Since two adjacent columns cannot both be occupied, each occupied column has height at most $m$. There are $\binom{s-j}{j}$ ways of choosing $j$ nonadjacent columns from $1,\ldots,s-1$. Hence
		$$N(s,ms+1)=\sum_{0\leq j\leq s/2}\binom{s-j}{j}m^j,\qquad
		\sum_{s=1}^\infty N(s,ms+1)z^s=\frac{z+mz^2}{1-z-mz^2}.$$
		For $t=ms-1$ we use the original numbering of the columns. The height of column $s-1$ is at most $m-1$ and the numerator becomes $z+(m-1)z^2$. This gives the results of Straub \cite{Straub} and of Nath and Sellers \cite{NathSellers}.
	\end{remark}
	
	\begin{remark}\label{rem:three}
		For $n\geq0$, put
		$$A_n=N(3n+1,3n+4),\qquad B_n=N(3n+2,3n+5).$$
		Taking $m=1$ in \eqref{eq:threeplus} and collecting the terms in $z^{3n+1}$ and $z^{3n+2}$, we obtain
		$$\sum_{n=0}^\infty A_nq^n=\frac{f^3(2f-1)}{(2-f)(1+f-f^3)},\qquad
		\sum_{n=0}^\infty B_nq^n=\frac{f^3(2+2f-f^2)}{(2-f)(1+f-f^3)},$$
		where $q=z^3$ and $f=f(q)=1+qf^2$. It follows that for $n\geq3$,
		$$\begin{aligned}
			A_n&=5A_{n-1}+2A_{n-2}+A_{n-3}+(4n+1)C_{n-1}-(n-1)C_{n-2},\\
			B_n&=5B_{n-1}+2B_{n-2}+B_{n-3}+(2n+1)C_{n-1}+2(n-1)C_{n-2}-C_n,
		\end{aligned}$$
		where $C_n=\frac{1}{n+1}\binom{2n}{n}$ and
		$$(A_0,A_1,A_2)=(1,8,50),\qquad (B_0,B_1,B_2)=(3,18,101).$$
	\end{remark}
	
	\medskip
	\begin{remark}
		The generating functions in Remark \ref{rem:three} also give binomial sums for $A_n$ and $B_n$. For $n\geq0$ and $k=0,1,2$, put
		$$b_{n,k}=\sum_{i=0}^n\sum_{j=0}^i\binom{i}{j}\binom{2n+i+j+2}{n-i-k},$$
		where a binomial coefficient with negative lower index is zero. Then
		$$A_n=b_{n,0}+2b_{n,1},\qquad B_n=3b_{n,0}-b_{n,2}.$$
	\end{remark}
	
	\medskip
	\begin{remark}
		Let $\rho$ be the positive root of $\rho^3=\rho+1$. For $j=1,2$, it follows from the generating functions in Remark \ref{rem:three} that
		$$N(3n+j,3n+j+3)=\frac{\rho^2+\rho+2}{3\rho^2-1}\rho^{6n+2j}
		-\frac{4(4-j)}{5}\frac{4^n}{\sqrt{\pi n}}+O\left(\frac{4^n}{n^{3/2}}\right) \qquad (n\to\infty).$$
		In particular, as $s$ tends to infinity with $3\nmid s$,
		$$N(s,s+3)\sim\frac{\rho^2+\rho+2}{3\rho^2-1}\rho^{2s}.$$
	\end{remark}
	
	\medskip
	\begin{remark}
		For $r=2$ or $3$, two marks in the same run at distance $r$ are necessarily consecutive marks on the circle. For $r=4$ and $s=9$, however, the set $S=\{1,3,5\}$ is admissible. The columns $1$ and $5$ belong to the same run, whereas the intervening column $3$ belongs to another. For $r\geq4$ we can still count the choices of heights on each run independently, but we need a different parametrization of the admissible sets to account for the interlacing of the runs.
	\end{remark}
	
	\medskip
	\begin{remark}
		Let $d=(s_1,\ldots,s_k)$ and $u=\min\{s_1,\ldots,s_k\}$. As in Definition \ref{def:tilde}, we consider $(s_1,\ldots,s_k)$-cores in which every row whose largest hook length exceeds $u-d$ contains a hook length divisible by $d$. We denote the number of such partitions with distinct parts by $\widetilde N(s_1,\ldots,s_k)$ and the number with unrestricted multiplicities by $\widetilde C(s_1,\ldots,s_k)$.
		
		Both numbers are finite. In particular, if $s=da$ and $t=db$, where $(a,b)=1$ and $a\leq b$, we have
		$$\widetilde C(s,t)=a^{d-1}\left(\frac{1}{a+b}\binom{a+b}{a}\right)^d.$$
		For the abacus decomposition of $(s,t)$-cores, see Aukerman, Kane and Sze \cite[Theorem 3.2]{AKS}.
	\end{remark}
	
	\section*{Acknowledgments}
	We specially thank to Professor Hamza Yesilyurt and Professor Ali Kemal Uncu, for their guidance and helpful feedback.
	
	\setlength{\bibsep}{6pt plus1pt minus1pt}
	

\begin{thebibliography}{99}
		
		\bibitem{Amdeberhan}
		T. Amdeberhan, \emph{Theorems, problems and conjectures}, \href{https://arxiv.org/abs/1207.4045}{arXiv:1207.4045} (2012).
		
		\bibitem{Anderson}
		J. Anderson, \emph{Partitions which are simultaneously $t_1$- and $t_2$-core}, Discrete Math. \textbf{248} (2002), 237-243.
		
		\bibitem{Armstrong}
		D. Armstrong, C. R. H. Hanusa and B. C. Jones, \emph{Results and conjectures on simultaneous core partitions}, European J. Combin. \textbf{41} (2014), 205-220.
		
		\bibitem{AKS}
		D. Aukerman, B. Kane and L. Sze, \emph{On simultaneous $s$-cores/$t$-cores}, Discrete Math. \textbf{309} (2009), 2712-2720.
		
		\bibitem{Aydemir}
		M. C. Aydemir, \emph{Maximum length and size of simultaneous core partitions with distinct parts}, \href{https://arxiv.org/abs/2610.35322}{arXiv:2610.35322} (2026).
		
		\bibitem{BaekNamYu}
		J. Baek, H. Nam and M. Yu, \emph{A bijective proof of Amdeberhan's conjecture on the number of $(s,s+2)$-core partitions with distinct parts}, Discrete Math. \textbf{341} (2018), 1294-1300.
		
		\bibitem{Burson}
		H. E. Burson, S. Sisneros-Thiry and A. Straub, \emph{Refined counting of core partitions into $d$-distinct parts}, Electron. J. Combin. \textbf{28} (2021), P1.37.
		
		\bibitem{Constantin}
		H. Constantin, B. Houston-Edwards and N. Kaplan, \emph{Numerical sets, core partitions, and integer points in polytopes}, in: Combinatorial and Additive Number Theory II, Springer Proc. Math. Stat. \textbf{220}, Springer, Cham, 2017, pp. 99-127.
		
		\bibitem{GarvanKimStanton}
		F. Garvan, D. Kim and D. Stanton, \emph{Cranks and $t$-cores}, Invent. Math. \textbf{101} (1990), 1-17.
		
		\bibitem{GKP}
		R. L. Graham, D. E. Knuth and O. Patashnik, \emph{Concrete mathematics}, 2nd ed., Addison-Wesley, Reading, MA, 1994.
		
		\bibitem{JamesKerber}
		G. James and A. Kerber, \emph{The representation theory of the symmetric group}, Encyclopedia Math. Appl. \textbf{16}, Addison-Wesley, Reading, MA, 1981.
		
		\bibitem{Johnson}
		P. Johnson, \emph{Lattice points and simultaneous core partitions}, Electron. J. Combin. \textbf{25} (2018), P3.47.
		
		\bibitem{Kravitz}
		N. Kravitz, \emph{On the number of simultaneous core partitions with $d$-distinct parts}, Discrete Math. \textbf{342} (2019), no. 12, 111592.
		
		\bibitem{NathSellers}
		R. Nath and J. A. Sellers, \emph{Abaci structures of $(s,ms\pm 1)$-core partitions}, Electron. J. Combin. \textbf{24} (2017), P1.5.
		
		\bibitem{OlssonStanton}
		J. B. Olsson and D. Stanton, \emph{Block inclusions and cores of partitions}, Aequationes Math. \textbf{74} (2007), 90-110.
		
		\bibitem{Paramonov}
		K. Paramonov, \emph{Cores with distinct parts and bigraded Fibonacci numbers}, Discrete Math. \textbf{341} (2018), 875-888.
		
		\bibitem{Pesikoff}
		E. Pesikoff, B. Przybocki and J. Xia, \emph{The Maximum Hook Length of $d$-Distinct Simultaneous Core Partitions }, Electron. J. Combin. \textbf{30} (2023), P3.30.
		
		\bibitem{Sahin}
		M. \c{S}ahin, \emph{Core partitions with $d$-distinct parts}, Australas. J. Combin. \textbf{72} (2018), 19-28.
		
		\bibitem{StanleyZanello}
		R. P. Stanley and F. Zanello, \emph{The Catalan case of Armstrong's conjecture on simultaneous core partitions}, SIAM J. Discrete Math. \textbf{29} (2015), 658-666.
		
		\bibitem{Straub}
		A. Straub, \emph{Core partitions into distinct parts and an analog of Euler's theorem}, European J. Combin. \textbf{57} (2016), 40-49.
		
		\bibitem{XiongDistinct}
		H. Xiong, \emph{Core partitions with distinct parts}, Electron. J. Combin. \textbf{25} (2018), P1.57.
		
		\bibitem{XiongLargest}
		H. Xiong, \emph{On the largest sizes of certain simultaneous core partitions with distinct parts}, European J. Combin. \textbf{71} (2018), 33-42.
		
		\bibitem{XiongYang}
		H. Xiong and L. Yang, \emph{On the largest size of $(s,s+3)$-core partitions with distinct parts}, Adv. in Appl. Math. \textbf{182} (2027), 103164. \href{https://doi.org/10.1016/j.aam.2026.103164}{doi:10.1016/j.aam.2026.103164}.
		
		\bibitem{XiongZang}
		H. Xiong and W. J. T. Zang, \emph{On the polynomiality and asymptotics of moments of sizes for random $(n,dn\pm 1)$-core partitions with distinct parts}, Sci. China Math. \textbf{64} (2021), 869-886.
		
		\bibitem{Yan}
		S. H. F. Yan, G. Qin, Z. Jin and R. D. P. Zhou, \emph{On $(2k+1,2k+3)$-core partitions with distinct parts}, Discrete Math. \textbf{340} (2017), no. 6, 1191-1202.
		
		\bibitem{Zaleski}
		A. Zaleski, \emph{Explicit expressions for the moments of the size of an $(s,s+1)$-core partition with distinct parts}, Adv. in Appl. Math. \textbf{84} (2017), 1-7.
		
		\bibitem{ZaleskiZeilberger}
		A. Zaleski and D. Zeilberger, \emph{Explicit expressions for the expectation, variance and higher moments of the size of a $(2n+1,2n+3)$-core partition with distinct parts}, J. Difference Equ. Appl. \textbf{23} (2017), 1241-1254.
		
	\end{thebibliography}
\end{document}